\documentclass[11pt]{article}

\usepackage[T1]{fontenc}
\usepackage{lmodern}
\usepackage{amsmath,amssymb,amsthm}
\usepackage[letterpaper,margin=1.05in]{geometry}
\usepackage{microtype}
\usepackage[hidelinks,pdfusetitle]{hyperref}

\newtheorem{theorem}{Theorem}
\newtheorem{lemma}[theorem]{Lemma}
\newtheorem{corollary}[theorem]{Corollary}
\newcommand{\ex}{\operatorname{ex}}
\newcommand{\F}{\mathbf F}
\newcommand{\GF}{\mathrm GF}

\title{A lower bound for the Tur\'an number of \texorpdfstring{$K_{3,5}$}{K(3,5)}}
\author{Ivan Livinsky}
\date{}

\begin{document}
\maketitle

\begin{abstract}
We prove the bound
$\ex(n,K_{3,5})\ge
\frac35\left(\frac45\right)^\frac23n^\frac53(1+o(1))$ as 
$n\to\infty$.
\end{abstract}

\section{Introduction}

Let $\ex(n,H)$ be the maximum number of edges in an $n$-vertex
graph containing no isomorphic copy of $H$. For fixed $2\le s\le t$, the
K\H{o}v\'ari--S\'os--Tur\'an theorem \cite{kst} gives
$\ex(n,K_{s,t})=O(n^{2-\frac1s})$. F\"uredi \cite{furedi} proved
$$
\ex(n,K_{s,t})\le
\frac12(t-s+1)^{1/s}n^{2-\frac1s}(1+o(1)).
$$
For sufficiently large $t$ relative to $s$, Bukh \cite{bukh} obtained
a lower bound of the same order. Variants of norm graphs
\cite{krs,ars} and constructions of Mont\'agh \cite{montagh} and Livinsky
\cite{livinsky} give, for every positive integer $r$,
$$
\ex(n,K_{3,\,2r^2+1})\ge
\frac12r^\frac23n^\frac53(1+o(1)).
$$
Taking $r=1$ yields a lower coefficient of $\frac12$ for $K_{3,3}$, and hence also for $K_{3,5}$.
We prove the following stronger bound.

\begin{theorem}\label{thm:main}
As \(n\to\infty\),
$$
\ex(n,K_{3,5})\ge
\frac35\left(\frac45\right)^\frac23n^\frac53(1+o(1)).
$$
\end{theorem}
The coefficient is \(0.5170643...\).

\section{Proof of the main theorem}
Let $p$ be a prime satisfying $p\equiv3\pmod{20}$.
 By quadratic reciprocity,
both $-1$ and $5$ are nonsquares in $\F=\GF(p)$. Put
$$
Q(x,y,z)=xy+z^2,\qquad R(x,y,z)=y^2-x^2+z^2.
$$
We construct a graph $G$ with the vertex set $A\sqcup B$, where $A=\F^3$ and $B\subseteq\F^3$ is a \textit{disjoint copy} of some subset of $A$. Let $|B|=m$.

Two vertices $u,v\in A$ are connected iff $Q(u-v)=-1$. Moreover, $u\in A$, $v\in B$ are connected iff $R(u-v)=-1$. There are no more edges; the vertices in $B$ form an independent set. Hence, a simple graph is constructed and we show that for some suitable choice of $m$ it provides the claimed asymptotic bound.

\paragraph{Some properties of the forms.} We prove two lemmas first.
\begin{lemma}
The level sets $Q=-1$ and $R=-1$ do not contain any affine lines.
\end{lemma}
\begin{proof}
 If $x$ or $y$ varies along a line in $Q=-1$, it reaches zero at some point,
forcing $z^2=-1$, which is impossible. If both are constant, then $z$ varies, but then $z^2$ cannot be constant along the line. The same conclusion holds for $R=-1$
because
$$
R(x,y,z)=Q(y-x,y+x,z),
$$
and the displayed change of coordinates is invertible.
\end{proof}
\begin{corollary}\label{line2}
Each translate of either level set $Q=-1$ or $R=-1$  meets any line in at most two points.
\end{corollary}

\begin{lemma}\label{dim2}
For every two-dimensional vector subspace $W\subset\F^3$, the
restrictions $Q|_W$ and $R|_W$ are linearly independent.
\end{lemma}
\begin{proof}
Consider a nonzero combination $\lambda Q+\mu R$. Its matrix has
determinant
$$
\left|
\begin{array}{ccc}
-\mu & \frac{1}{2}\lambda & 0\\
\frac{1}{2}\lambda & \mu & 0\\
0 & 0 & \lambda+\mu
\end{array}
\right|=
  -\frac{(\lambda+\mu)(\lambda^2+4\mu^2)}4.
$$
Since $-1$ is a nonsquare, we have $\lambda^2+4\mu^2\neq 0$, and the determinant is nonzero unless
$\lambda=-\mu$. In the nonsingular case the form cannot vanish on a
two-dimensional subspace: polarization would give $W\subseteq W^\perp$,
but $\dim W^\perp=1$. In the exceptional case the form is a nonzero
multiple of
$$
R-Q=y^2-xy-x^2.
$$
This vanishes only when $x=y=0$. Indeed, if $x\neq 0$ for a vanishing point then $t^2-t-1=0$, where $t=y/x$. This is equivalent to $(2t-1)^2=5$, which is impossible, since $5$ is a quadratic non-residue modulo $p$.

Hence, in this case the form  
cannot vanish on a two-dimensional subspace either.
\end{proof}

\paragraph{Common neighbors.}
For a vertex set $T$ let $N(T)=\bigcap\limits_{v\in T}N_G(v)$ be the set of common neighbors of $T$ in $G$.
We prove that $|N(T)|\le 4$ when $T$ is a triple.
 
\begin{lemma}
Let $T=\{u_1,u_2,u_3\}\subset\F^3$ be a triple. 
Let $F=Q$ or $F=R$. Then $C=\{x|F(x-u_i)=-1\text{ for }i=1,2,3\}$
satisfies $|C|\leq 2$.	
\end{lemma}
\begin{proof}
	
Write $F(x)=x^\top Mx$ for the corresponding symmetric matrix $M$.
Subtraction gives
$$
x\in C\ \Longrightarrow\
2(u_i-u_1)^\top Mx=F(u_i)-F(u_1),\quad i=2,3.
$$
Let $u_1,u_2,u_3$ be noncollinear. Then the vectors $u_3-u_1$ and $u_2-u_1$
are linearly independent and the two equations above define an affine line $L$. We have $C\subseteq L$. Then Corollary~\ref{line2} implies $|C|\leq 2$.

If $u_1,u_2,u_3$ are collinear then $x-u_1,x-u_2,x-u_3$ would be three distinct collinear points of the level set $F=-1$, which is impossible. Hence, in this case $C=\varnothing$.
\end{proof}

\begin{corollary}
If $T\subseteq A$ or $T\subseteq B$ then $|N(T)\cap A|\le 2$ and $|N(T)\cap B|\le 2$, implying $|N(T)|\le 4$ for these cases.
\end{corollary}
Next we consider mixed triples.
\begin{lemma}
Let a triple $T$ meet both $A$ and $B$.
Then $|N(T)|\le 4$.
\end{lemma}
\begin{proof}
Assume $u_1,u_2\in A$, $u_3\in B$ first. 
Let $C=N(T)\subseteq A$. We have that
$$
 C=\{x|Q(x-u_1)=Q(x-u_2)=R(x-u_3)=-1\}.
$$
The first two equations yield
$$
 C\subseteq\{x|2(u_2-u_1)^{\mathsf T}Mx=Q(u_2)-Q(u_1)\}
 =x_0+W
$$
where $M$ is the matrix of $Q$, $x_0\in\F^3$, and $W\subset\F^3$ is a subspace of dimension $2$. Indeed, $M$ is nonsingular and $u_2-u_1\ne0$, so the displayed linear equation defines an affine plane.

On $W$, define $f(w)=Q(x_0+w-u_1)+1$ and
$g(w)=R(x_0+w-u_3)+1$.
Choose linear coordinates on $W$ and regard $f$ and $g$ as polynomials of degree at most two in these coordinates.
Expanding the translated quadratic forms gives
$$
f(w)=Q(w)+q(w)+c,\qquad
g(w)=R(w)+r(w)+d,
$$
where $q,r$ are linear forms on $W$ and $c,d\in\F$ are constants. Thus translation changes only the linear and constant terms, and the homogeneous parts of degree two are $Q|_W$ and $R|_W$, respectively.

Suppose that $af+bg=0$ as a polynomial on $W$, for some $a,b\in\F$. Comparing the homogeneous terms of degree two gives
$$
aQ|_W+bR|_W=0.
$$
By Lemma~\ref{dim2}, the restrictions $Q|_W$ and $R|_W$ are linearly independent, so $a=b=0$. Therefore $f$ and $g$ are linearly independent.

Suppose that $C$ contains five distinct points $x_1,\ldots,x_5$, and put $w_i=x_i-x_0\in W$. Then $f(w_i)=g(w_i)=0$ for $i=1,\ldots,5$. No three of the $w_i$ are collinear, by Corollary~\ref{line2} applied to $Q(x-u_1)=-1$.

Let $\ell=0$ be an affine linear equation on $W$ defining the line through $w_1,w_2$. Parametrize this line by $w=w_1+t(w_2-w_1)$. The restrictions of $f$ and $g$ are univariate polynomials of degree at most two vanishing at $t=0$ and $t=1$. Each is therefore a scalar multiple of $t(t-1)$, with the zero multiple allowed. Hence there are $a,b\in\F$, not both zero, such that
$$
h=af+bg
$$
has zero restriction as a polynomial on the line. Since $f$ and $g$ are linearly independent, $h\ne0$. Taking $\ell$ as one affine coordinate on $W$, the zero restriction says that every monomial of $h$ is divisible by $\ell$. Thus
$$
h= k\ell 
$$
for a nonzero affine linear polynomial $k$ on $W$.

Now $h(w_i)=0$ for $i=3,4,5$, while $\ell(w_i)\ne0$, because no three of the five points are collinear. Thus
$$
k(w_3)=k(w_4)=k(w_5)=0.
$$
But $w_3,w_4,w_5$ are noncollinear, so an affine linear polynomial vanishing at all three must be zero. This gives $k=0$, a contradiction.

Therefore $|C|\le 4$. In the remaining case $u_1\in A$, $u_2,u_3\in B$, the common neighbors lie in $A$ and satisfy $Q(x-u_1)=R(x-u_2)=R(x-u_3)=-1$. Subtracting the two $R$-equations defines an affine plane, since the matrix of $R$ is nonsingular. The restrictions of $Q(x-u_1)+1$ and $R(x-u_2)+1$ to this plane have linearly independent quadratic parts by Lemma~\ref{dim2}. The same argument gives at most four common zeros.
\end{proof}

Hence, for any triple $T$ of vertices we have that
$$
\begin{array}{c|cc}
|T|=3 & |N(T)\cap A| & |N(T)\cap B|\\ \hline
T\subseteq A & \le2 & \le2\\
|T\cap A|=2 & \le4 & 0\\
|T\cap A|=1 & \le4 & 0\\
T\subseteq B & \le2 & 0
\end{array}
$$
this implies the following result:
\begin{corollary}
The graph $G$ is $K_{3,5}$-free.
\end{corollary}

\paragraph{Counting edges.}
For each $z\in\F$, the equation $xy=-1-z^2$ has $p-1$ solutions.
Thus both level sets have $p(p-1)$ points. Therefore, the numbers $n$, $e$ of vertices and edges of $G$ satisfy
$$
n=p^3+m,\qquad
e=\left(\frac{p^3}{2}+m\right)p(p-1).
$$
We never actually selected $B$. The ratio $e/n^\frac53$ is maximized when $m=\frac{1}{4}p^3$, so we choose $B$ to be arbitrary with $m\sim\frac{1}{4}p^3$. We can now complete the Theorem.

\begin{proof}[Proof of Theorem~\ref{thm:main}]
For each sufficiently large $n$, let $p$ be the largest prime
$p\equiv3\pmod{20}$ not exceeding $(4n/5)^\frac13$. The prime number theorem
for arithmetic progressions \cite{davenport} implies
$p\sim(4n/5)^\frac13$. Thus $m=n-p^3$ satisfies
$m/p^3\to1/4$, and $0\le m\le p^3$ for all sufficiently large $n$.
For this choice,
$$
  \frac{e}{n^{\frac53}}
  =\frac{\bigl(1/2+m/p^3\bigr)(1-1/p)}
         {(1+m/p^3)^\frac53}
  \longrightarrow
  \frac34\left(\frac45\right)^\frac53.
$$
\end{proof}

\section{A single large construction}\label{sec:finite}
We don't think that the constant $\frac34\left(\frac45\right)^\frac53$ is optimal.
As evidence we present a large $K_{3,5}$-free graph $H$ whose normalized edge count is
larger than the coefficient in Theorem~\ref{thm:main}.
However, this is only a single graph, not a family.

Let $\F=\GF(2)[\theta]/(\theta^{11}+\theta^2+1)$ be a finite field of order $2^{11}$. Let $L$ be the
five-dimensional binary subspace spanned by
$$
 1,\quad \theta,\quad \theta^4+\theta^3+\theta^2,\quad
 \theta^7+\theta^3,\quad \theta^9+\theta^8+\theta^3+\theta^2.
$$
\begin{lemma}\label{Sidon}
The space $L$ is a binary Sidon space~\cite{roth}, i.e. for all $a,b,c,d\in L\setminus\{0\}$
the equality $ab=cd$ is possible iff $\{a,b\}=\{c,d\}$.
\end{lemma}
We provide a computational proof for this in the appendix below.
\begin{corollary}\label{dimm}
Let $u,v\in\F$, $u,v\ne 0$, and $u\ne v$. Then $\dim (uL\cap vL) \leq 1$.
\end{corollary}
\begin{proof}
If $\dim(uL\cap vL)\geq 2$ then we can choose two distinct nonzero elements $uc=va$, $ub=vd$ of $uL\cap vL$
where $a,b,c,d\in L\setminus\{0\}$.
Hence, we have $c\neq b$ and $a\neq d$; moreover, $u\neq v$ implies $a\neq c$ and $b\neq d$.
But then $u/v=a/c=d/b$ implies $ab=cd$, and from Lemma~\ref{Sidon} it follows either $a=c$ or $a=d$, contradicting the inequalities above.
\end{proof}

\medskip
Using the absolute trace $\operatorname{Tr}:\F\to\GF(2)$, put
$$
 K=L^\perp=\{z\in\F|\operatorname{Tr}(\ell z)=0
                       \text{ for every }\ell\in L\},
 \qquad \pi:\F\to \F/K,
$$
where $\pi$ is the quotient map. The trace pairing is nondegenerate,
so $\dim K=6$ and $|\F/K|=32$. Define a simple graph $H$ on $\F\times(\F/K)$ by joining distinct
vertices $(x,a)$ and $(y,b)$ precisely when
$$
a+b=\pi(xy).
$$

\begin{theorem}
The graph $H$ is $K_{3,5}$-free.
\end{theorem}
\begin{proof}
Two distinct vertices with
the same first coordinate have no common neighbors. For three vertices
$(x_i,a_i)$ with distinct first coordinates, put
$u=x_2+x_1$ and $v=x_3+x_1$. A common neighbor $(y,b)$ satisfies
$$
\pi(uy)=a_2+a_1,\qquad \pi(vy)=a_3+a_1.
$$
If this system has a solution, its solution set is a coset of
$(uL)^\perp\cap(vL)^\perp=(uL+vL)^\perp$. Since $u,v$ are distinct and nonzero,
$$
\dim(uL+vL)=10-\dim(uL\cap vL)\ge9,
$$
by Corollary~\ref{dimm}. Therefore, $\dim\big((uL+vL)^\perp\big)\le 2$.

There are consequently at most $2^{2}=4$ choices for $y$, and
$b=a_1+\pi(x_1y)$ is then uniquely determined.

\end{proof}

\medskip
For each vertex, every $y\in\F$ determines exactly one candidate
neighbor, with second coordinate $b=a+\pi(xy)$. A candidate is the
vertex itself exactly when $\pi(x^2)=0$. Since squaring permutes $\F$,
there are $|K||\F/K|=2048$ such loops to remove. Therefore
$$
 |V(H)|=2^{16}=65\,536,\qquad
 |E(H)|=\frac{2^{16}\cdot2^{11}-2^{11}}2=67107840,
$$
and
$$
 \frac{|E(H)|}{|V(H)|^{5/3}}=0.6299509\ldots .
$$
This significantly exceeds the coefficient $0.5170643\ldots$ in
Theorem~\ref{thm:main} and suggests that a larger asymptotic coefficient
may be attainable. A single graph does not establish such an improvement;
the challenge is to extend this example to a suitable infinite family.

\appendix
\section{Verification of the finite construction}\label{app:verification}

The only computational ingredient is the following property of $L$:
the $496$ unordered products of two nonzero elements, with repetition
allowed, are all distinct. The Python code below verifies both the field
representation and this property. Integers encode binary polynomial
coefficients; thus $2053$ represents $x^{11}+x^2+1$, and
\texttt{\^{}} denotes exclusive or.

\pagebreak
\begin{verbatim}
def mul(a, b):
    r = 0
    while b:
        if b & 1:
            r ^= a
        b >>= 1
        a <<= 1
        if a & 2048:
            a ^= 2053
    return r

x, powers = 1, set()
for _ in range(2047):
    powers.add(x)
    x = mul(x, 2)
assert x == 1 and len(powers) == 2047

L = [0]
for b in [1, 2, 28, 136, 780]:
    L += [a ^ b for a in L]
S = sorted(set(L) - {0})
assert len(S) == 31
assert len({mul(a, b) for i, a in enumerate(S) for b in S[i:]}) == 496
\end{verbatim}
The first assertion shows that all nonzero residue classes are powers
of $\theta$ and are invertible, so the quotient is indeed a field.
The remaining assertions verify $\dim L=5$ and verify Lemma~\ref{Sidon}.

\end{document}